\pdfoutput=1
\documentclass[11pt,a4paper]{article}
\usepackage[T1]{fontenc}
\usepackage[utf8]{inputenc}
\usepackage{lmodern,amsmath,amssymb,amsthm,mathtools,comment}
\usepackage[margin=20mm]{geometry}
\usepackage{microtype}
\usepackage{enumitem,xcolor}
\usepackage[numbers,sort&compress]{natbib}
\usepackage[colorlinks=true,linkcolor=red!85!black,citecolor=blue!85!black,urlcolor=blue!85!black]{hyperref}
\hypersetup{pdftitle={A Proof of Mader's Subdivision Conjecture}}
\usepackage{aliascnt}
\usepackage[noabbrev,capitalise]{cleveref}
\theoremstyle{plain}
\newtheorem{theorem}{Theorem}[section]
\newaliascnt{lemma}{theorem}
\newtheorem{lemma}[lemma]{Lemma}
\aliascntresetthe{lemma}
\newaliascnt{proposition}{theorem}

\aliascntresetthe{proposition}
\newaliascnt{corollary}{theorem}

\aliascntresetthe{corollary}
\newaliascnt{conjecture}{theorem}
\newtheorem{conjecture}[conjecture]{Conjecture}
\aliascntresetthe{conjecture}
\newaliascnt{question}{theorem}
\newtheorem{question}[question]{Question}
\aliascntresetthe{question}
\theoremstyle{remark}
\newaliascnt{remark}{theorem}

\aliascntresetthe{remark}
\crefname{theorem}{Theorem}{Theorems}
\crefname{lemma}{Lemma}{Lemmas}
\crefname{proposition}{Proposition}{Propositions}
\crefname{corollary}{Corollary}{Corollaries}
\crefname{conjecture}{Conjecture}{Conjectures}
\crefname{question}{Question}{Questions}
\crefname{remark}{Remark}{Remarks}
\setlist{itemsep=2pt,topsep=4pt}
\allowdisplaybreaks[2]
\newcommand{\TT}{\mathit{TT}}
\DeclarePairedDelimiter{\floor}{\lfloor}{\rfloor}
\DeclarePairedDelimiter{\ceil}{\lceil}{\rceil}

\begin{document}
\title{A Proof of Mader's Subdivision Conjecture}

\author{Yufei Chang\thanks{School of Mathematics, Shandong University, Jinan, Shandong 250100, China. Supported by National Natural Science Foundation of China (No.~12571373). Emails: \texttt{202420326@mail.sdu.edu.cn} (Y.~Chang), \texttt{zhilanwang@sdu.edu.cn} (Z.~Wang), \texttt{shuowei@mail.sdu.edu.cn} (S.~Wei).}
\and Yangyang Cheng\thanks{Faculty of Computer Science and Mathematics, University of Passau, Passau, Germany. Partially supported by the Deutsche Forschungsgemeinschaft (DFG, German Research Foundation)-542321564. Email: \texttt{yangyang.cheng@uni-passau.de}.}
\and Zhilan Wang\footnotemark[1]
\and Shuo Wei\footnotemark[1]}
\date{}
\maketitle
\vspace{-7mm}
\begin{abstract}
\noindent
In 1985, Mader conjectured that for every positive integer $k$, there exists an integer $f(k)$ such that every digraph with minimum outdegree at least $f(k)$ contains a subdivision of the transitive tournament of order $k$. We resolve this long-standing conjecture by showing that $f(k)\leq 27k^4$.


\end{abstract}

\section{Introduction}\label{sec:intro}

A classical theorem of Mader~\cite{M67} states that every graph of sufficiently large average degree contains a subdivision of the complete graph $K_k$. Bollob\'{a}s and Thomason~\cite{BT} and Koml\'{o}s and Szemer\'{e}di~\cite{KS} independently proved that average degree $O(k^2)$ suffices, which is best possible up to a constant factor. For digraphs, minimum outdegree is the natural analogue of minimum degree, yet arbitrarily large minimum outdegree does not force subdivisions of complete digraphs. Indeed, Thomassen~\cite{Thomassen} constructed digraphs of arbitrarily large minimum outdegree with no directed cycles of even length; in particular, such digraphs contain no subdivision of the complete digraph of order three. This motivates studying subdivisions of acyclic digraphs.

Throughout, digraphs are finite and nonempty, may contain opposite arcs, and contain no loops or parallel arcs. All paths and walks are directed. For a digraph $D$, write $V=V(D)$ and let $\delta^+(D)$ denote its minimum outdegree. A \textbf{subdivision} of a digraph $F$ in $D$ consists of distinct vertices $v_x\in V$ for $x\in V(F)$, called \textbf{branch vertices}, and a path from $v_x$ to $v_y$ for each arc $(x,y)$ of $F$. These paths are pairwise internally vertex-disjoint, and no branch vertex is internal to any of them. Let $\TT_k$ denote the \textbf{transitive tournament} with vertex set $\{1,\ldots,k\}$ and arcs $(i,j)$ for all $1\leq i<j\leq k$. In particular, a subdivision of $\TT_k$ in $D$ consists of distinct branch vertices $v_1,\ldots,v_k\in V$ together with pairwise internally vertex-disjoint paths from $v_i$ to $v_j$ for all $1\leq i<j\leq k$ whose internal vertices avoid $\{v_1,\ldots,v_k\}$.

In 1985, Mader proposed the following conjecture.

\begin{conjecture}[Mader~\cite{M85}]
\label{conj}
For every positive integer $k$, there is a least nonnegative integer $f(k)$ such that every digraph $D$ with $\delta^+(D)\geq f(k)$ contains a subdivision of $\TT_k$.
\end{conjecture}

As noted in~\cite{KOY}, it is easy to verify that $f(k)=k-1$ for $k\leq 3$. Mader~\cite{M96} proved that minimum outdegree three suffices for $\TT_4$, whereas even the case $k=5$ remained open. Aboulker et al.~\cite{Aboulker} established the existence of an outdegree bound for several restricted families of acyclic digraphs, including oriented paths and in-arborescences. For digraphs of order $n$, a result of K\"{u}hn, Osthus, and Young~\cite{KOY} implies that minimum outdegree $\sqrt{8k}\,n^{3/4}$ suffices for a subdivision of $\TT_k$. However, this bound depends on the order of the host digraph, whereas Mader's conjecture asks for a bound depending only on $k$. There is also a related result for immersions of $\TT_k$: Lochet~\cite{Lochet} proved that a minimum outdegree depending only on $k$ suffices, confirming a conjecture of DeVos, McDonald, Mohar, and Scheide~\cite{DM12}. Unlike subdivisions, immersions require only that the paths corresponding to distinct arcs be pairwise arc-disjoint. Thus, the subdivision problem imposes the stronger requirement of internally vertex-disjoint paths.

In this paper, we resolve \cref{conj} by establishing the following polynomial bound.

\begin{theorem}\label{thm}
Let $k$ be a positive integer. Every digraph $D$ with $\delta^+(D)\geq 27k^4$ contains a subdivision of $\TT_k$.
\end{theorem}

As observed by Aboulker et al.~\cite{Aboulker}, every acyclic digraph of order $k$ embeds in $\TT_k$ by a topological ordering of its vertices. Hence, \cref{thm} also yields a subdivision of every acyclic digraph of order $k$.

\paragraph{Proof strategy and organization.}
A natural starting point is to choose the branch vertices in order along a directed walk. Each branch vertex can then reach all subsequent ones, but the subwalks between them overlap and pass through intermediate branch vertices. We therefore seek a family of alternative paths for each pair.

K\"{u}hn, Osthus, and Young~\cite{KOY} found many internally disjoint short paths for each pair and selected them greedily. Instead, we allow paths within a family to overlap and measure its cost by the expected number of internal vertices shared by two paths chosen independently and uniformly from it. In \cref{sec2}, we show that controlling the total cost across these families suffices to select pairwise internally disjoint paths avoiding all branch vertices.

To obtain such families, we use the large minimum outdegree in \cref{sec3} to grow trees of directed walks. We either find a subdivision of $\TT_k$ directly or obtain a tree in which the expected number of vertices other than the starting vertex shared by two independent walks from a node to uniformly chosen leaves reaches a suitable threshold only at the root. In \cref{sec4}, we select candidate branch vertices along a single root-to-leaf path. The large overlap at the root gives an initial potential of at least $k$, while the smaller overlaps below the root control the cost of selecting additional candidates. We can therefore descend to a leaf without decreasing the potential and complete the proof using \cref{sec2}. Finally, \cref{sec5} gives a quadratic lower bound and an open question.

\section{Choosing internally disjoint paths}\label{sec2}

Throughout, by a \textbf{family} we mean a finite nonempty multiset of subsets of $V$. The \textbf{frequency} $\mu(w)$ of $w\in V$ in a family $\mathcal{F}$ is the fraction of members of $\mathcal{F}$ containing $w$, and the \textbf{cost} $c(\mathcal{F})$ of $\mathcal{F}$ is the expected intersection size of two members chosen independently and uniformly at random from $\mathcal{F}$. Counting by common vertices gives
\[
 c(\mathcal{F})=\frac{1}{|\mathcal{F}|^2}\sum_{A,B\in\mathcal{F}}|A\cap B|
 =\sum_{w\in V}\mu(w)^2.
\]
When a family consists of paths, we apply these definitions to their sets of internal vertices.

We first show that a bound on the total cost allows us to choose pairwise disjoint sets from a collection of families.

\begin{lemma}\label{lemfamily}
Let $r\geq 1$ be an integer, and let $\mathcal{F}_1,\ldots,\mathcal{F}_r$ be families. If $\sum_{i=1}^r c(\mathcal{F}_i)<1/2$, then there exist pairwise disjoint sets $A_1,\ldots,A_r$ with $A_i\in\mathcal{F}_i$ for all $1\leq i\leq r$.
\end{lemma}

\begin{proof}
We proceed by induction on $r$. Any family of cost zero contains only $\emptyset$, so choosing $\emptyset$ from each such family leaves only families of positive cost. If at most one family remains, the assertion is immediate. Otherwise, relabel the remaining families as $\mathcal{F}_0,\mathcal{F}_1,\ldots,\mathcal{F}_m$ with $m\geq 1$ so that $c(\mathcal{F}_0)$ is largest. For each $0\leq i\leq m$, let $c_i=c(\mathcal{F}_i)$ and let $\mu_i(w)$ be the frequency of $w\in V$ in $\mathcal{F}_i$. Set $c=c_0$ and $S=\sum_{i=1}^m c_i$, so $c+S<1/2$.

For each $A\in\mathcal{F}_0$, every $w\in A$ satisfies $\mu_0(w)>0$, so we may define
\[
 X(A)=\sum_{w\in A}\mu_0(w)
 \qquad\text{and}\qquad
 Y(A)=\sum_{w\in A}\frac{1}{\mu_0(w)}\sum_{i=1}^m\mu_i(w)^2.
\]
For each $A\in\mathcal{F}_0$ and $1\leq i\leq m$, let $p_i(A)$ be the fraction of members of $\mathcal{F}_i$ meeting $A$. Applying the union bound and the Cauchy--Schwarz inequality for each $i$ gives
\[
 \sum_{i=1}^m p_i(A)^2
 \leq\sum_{i=1}^m\Bigl(\sum_{w\in A}\mu_i(w)\Bigr)^2
 \leq X(A)\cdot Y(A).
\]
If $A\in\mathcal{F}_0$ is chosen uniformly at random, then each $w\in V$ lies in $A$ with probability $\mu_0(w)$, so $\mathbb{E}[X(A)]=c$ and $\mathbb{E}[Y(A)]\leq S$. Hence there exists $A\in\mathcal{F}_0$ with $X(A)/c+Y(A)/S\leq 2$. Fix such a set $A$ and write $p_i=p_i(A)$ we have $\sum_{i=1}^m p_i^2\leq X(A)Y(A)\leq cS$.

For each $1\leq i\leq m$, we have $p_i^2\leq cS<c/2$, and since $c+S<1/2$,
\[
 (1-p_i)^2=\Bigl(2p_i-\frac{1}{2}\Bigr)^2+\frac{3}{4}-3p_i^2>\frac{3}{4}-\frac{3c}{2}>\frac{3S}{2}.
\]
In particular, $p_i<1$, so deleting all members of $\mathcal{F}_i$ meeting $A$ leaves a nonempty family $\mathcal{F}_i'$. Because $\sum_{B,B'\in\mathcal{F}_i'}|B\cap B'|\leq \sum_{B,B'\in\mathcal{F}_i}|B\cap B'|$ and $|\mathcal{F}_i'|=(1-p_i)|\mathcal{F}_i|$, we have $c(\mathcal{F}_i')\leq c_i(1-p_i)^{-2}$. Together with $c_i\leq c$ and $(1-p_i)^2>3S/2$, this gives
\[
 c(\mathcal{F}_i')-c_i
 \leq c_i\bigl((1-p_i)^{-2}-1\bigr)
 =2c_ip_i+\frac{c_i(3-2p_i)p_i^2}{(1-p_i)^2}
 \leq c_i^2+p_i^2+\frac{2c}{S}p_i^2.
\]
Since $\sum_{i=1}^m c_i^2\leq cS$ and $\sum_{i=1}^m p_i^2\leq cS$, summing over $1\leq i\leq m$ yields $\sum_{i=1}^m \bigl(c(\mathcal{F}_i')-c_i\bigr)\leq 2cS+2c^2<c$. Thus $\sum_{i=1}^m c(\mathcal{F}_i')<S+c<1/2$. Applying the induction hypothesis to $\mathcal{F}_1',\ldots,\mathcal{F}_m'$ and adding $A$ completes the proof.
\end{proof}

Using \cref{lemfamily}, we next derive two conditions guaranteeing a subdivision of $\TT_k$.

\begin{lemma}\label{lemcondition}
Let $m\geq k\geq 3$ be integers, and let $v_1,\ldots,v_m$ be distinct vertices of a digraph $D$. For each pair $1\leq i<j\leq m$, let $\mathcal{F}_{ij}$ be a family of paths in $D$ from $v_i$ to $v_j$. Set $S=\sum_{1\leq i<j\leq m} c(\mathcal{F}_{ij})$ and $M=\max_{1\leq i<j\leq m} c(\mathcal{F}_{ij})$. Then $D$ contains a subdivision of $\TT_k$ if either of the following conditions holds:
\begin{enumerate}[label=\textup{(\roman*)}]
\item $m=k$ and $2S+(k-2)M<1$;
\item $m-(9k/8)S\geq k$.
\end{enumerate}
\end{lemma}

\begin{proof}
For (i), fix $1\leq i<j\leq k$, and let $p$ be the fraction of paths in $\mathcal{F}_{ij}$ that have an internal vertex in $\{v_1,\ldots,v_k\}$. Since no path from $v_i$ to $v_j$ has $v_i$ or $v_j$ as an internal vertex, the union bound implies that the $k-2$ remaining vertices in $\{v_1,\ldots,v_k\}$ have total frequency at least $p$. By the Cauchy--Schwarz inequality, they contribute at least $p^2/(k-2)$ to $c(\mathcal{F}_{ij})$. Thus $p^2\leq (k-2)c(\mathcal{F}_{ij})\leq (k-2)M<1$, so $p<1$ and deleting all paths meeting these $k-2$ vertices internally leaves a nonempty family $\mathcal{F}_{ij}'$. In $\mathcal{F}_{ij}'$, these $k-2$ vertices have frequency $0$ and every other frequency increases by a factor of at most $(1-p)^{-1}$, so
\[
 c(\mathcal{F}_{ij}')\leq\frac{c(\mathcal{F}_{ij})-p^2/(k-2)}{(1-p)^2}\leq\frac{c(\mathcal{F}_{ij})}{1-(k-2)c(\mathcal{F}_{ij})}\leq\frac{c(\mathcal{F}_{ij})}{1-(k-2)M},
\]
where the second inequality is equivalent to $\bigl(p-(k-2)c(\mathcal{F}_{ij})\bigr)^2\geq 0$. Summing over all $1\leq i<j\leq k$ gives $\sum_{1\leq i<j\leq k} c(\mathcal{F}_{ij}')\leq S/\bigl(1-(k-2)M\bigr)<1/2$. Applying \cref{lemfamily} to the families $\mathcal{F}_{ij}'$ yields a subdivision of $\TT_k$.

For (ii), we first note that it suffices to have $S<1/2$ and $kS<m-k+1$. Indeed, since $m\geq k\geq 3$, we have $\binom{m}{2}>m-k$, so we may delete $m-k$ vertices meeting each of the $m-k$ pairs of largest cost, leaving $k$ vertices. None of these $m-k$ pairs remains, so each has cost at least the maximum remaining cost $M'$. Hence the remaining total cost $S'$ satisfies $S'+(m-k)M'\leq S$ and $S'\geq M'$. Writing $S'+(m-k)M'=(S'-M')+(m-k+1)M'$, we obtain
\[
 2S'+(k-2)M'
 =2(S'-M')+kM'
 \leq\max\Bigl\{2,\frac{k}{m-k+1}\Bigr\}\bigl(S'+(m-k)M'\bigr)
 \leq\max\Bigl\{2,\frac{k}{m-k+1}\Bigr\}S<1,
\]
so part~(i) yields a subdivision of $\TT_k$.

In general, we have $S\leq 8(m-k)/(9k)$. Set $r=\floor{3k/2}$. If $m\leq r$, then $m-k\leq k/2$, so $S\leq 8(m-k)/(9k)\leq 4/9<1/2$ and $kS\leq 8(m-k)/9<m-k+1$, and we are done. Otherwise $m>r$, so $\binom{r}{2}/\binom{m}{2}=(r/m)(r-1)/(m-1)<(r/m)^2$, and the average total cost over all $r$-subsets of $\{v_1,\ldots,v_m\}$ is
\[
 \frac{\binom{r}{2}}{\binom{m}{2}}\cdot S
 <\Bigl(\frac{r}{m}\Bigr)^2\cdot\frac{8(m-k)}{9k}
 \leq\frac{2k(m-k)}{m^2}\leq\frac{1}{2},
\]
where the last inequality is equivalent to $(m-2k)^2\geq 0$. Passing to an $r$-subset of $\{v_1,\ldots,v_m\}$ of total cost less than $1/2$ in its original order yields both bounds, since $r-k+1>k/2$.
\end{proof}

\section{Trees of directed walks}\label{sec3}

We consider finite rooted trees with all edges directed away from the root, and we refer to their vertices as nodes. A \textbf{walk tree} in a digraph $D$ is such a tree $T$ together with a labeling $\ell\colon V(T)\to V$ such that $(\ell(u),\ell(v))$ is an arc of $D$ whenever $v$ is a child of $u$. Note that distinct children of the same node may have the same label. Write $T_u$ for the subtree rooted at a node $u$. We regard $u$ as a descendant of itself and call its other descendants proper descendants, and a leaf is a node with no children. The labels along the path from $u$ to a descendant $v$ form a walk in $D$, called the walk from $u$ to $v$.

Let $u$ be a node of $T$, $N_T^+(u)$ be its set of children, and let $L_u$ be the number of leaves of $T_u$. Given $y\in V\setminus\{\ell(u)\}$, define $g_u(y)$ as the fraction of leaves of $T_u$ for which the walk from $u$ to the leaf visits $y$, and set $g_u(\ell(u))=0$. Choose two leaves of $T_u$ independently and uniformly at random, and let $h(u)$ be the expected number of vertices other than $\ell(u)$ visited by both of their walks from $u$. By linearity of expectation, $h(u)=\sum_{y\in V} g_u(y)^2$. When $u$ is not a leaf and $y\neq\ell(u)$, consider any child $v\in N_T^+(u)$. If $\ell(v)=y$, then the walk from $u$ to every leaf of $T_v$ visits $y$ while $g_v(y)=0$; if $\ell(v)\neq y$, then precisely $L_v g_v(y)$ leaves of $T_v$ have this property. Summing over all $v\in N_T^+(u)$ gives
\begin{equation}\label{eq:rec}
 L_u g_u(y)=\sum_{v\in N_T^+(u)} L_v\bigl(\mathbf{1}_{\{\ell(v)=y\}}+g_v(y)\bigr)
 \qquad\text{for }y\neq\ell(u).
\end{equation}

Let $u$ be a node and let $y\in V$. If $g_u(y)>0$, consider the leaves of $T_u$ for which the walk from $u$ to the leaf visits $y$. For each such leaf, truncate this walk at its first visit to $y$ and choose a path from $\ell(u)$ to $y$ obtained by deleting closed subwalks. Let $\mathcal{F}_u(y)$ be the family of paths so obtained, and set $c_u(y)=c(\mathcal{F}_u(y))$. If $g_u(y)=0$, set $c_u(y)=0$.

The next lemma bounds the quantities $g_u(y)^2c_u(y)$ both individually and in total.

\begin{lemma}\label{lem31}
Let $\alpha,\eta>0$, and let $u$ be a node of a walk tree $T$ in a digraph $D$. Suppose that $g_v(y)\leq\alpha$ and $h(v)\leq\eta$ for all $v\in V(T_u)$ and $y\in V$. Then $g_u(y)^2c_u(y)\leq\alpha^2\eta$ for all $y\in V$, and $\sum_{y\in V}g_u(y)^2c_u(y)\leq\eta^2$.
\end{lemma}

\begin{proof}
For each $w\in V\setminus\{\ell(u)\}$, let $U_w$ be the set of proper descendants $v$ of $u$ such that the walk from $u$ to $v$ first visits $w$ at $v$. Since no node in $U_w$ is a proper descendant of another, the subtrees $T_v$ with $v\in U_w$ are pairwise disjoint. Together they contain precisely those leaves of $T_u$ whose walks from $u$ visit $w$. Hence $\sum_{v\in U_w} L_v=L_u g_u(w)$.

Fix $y\in V$ with $g_u(y)>0$, and let $\mu(w)$ be the frequency of $w\in V$ in $\mathcal{F}_u(y)$. Since $|\mathcal{F}_u(y)|=L_u g_u(y)$, exactly $L_u g_u(y)\mu(w)$ leaves of $T_u$ give rise to paths containing $w$ as an internal vertex. For $w\notin\{\ell(u),y\}$, the walk from $u$ to each such leaf must visit $w$ before reaching $y$ for the first time. Hence the leaf lies in $T_v$ for some $v\in U_w$, and the walk from $v$ to it visits $y$. Since $\ell(v)=w\neq y$ for every $v\in U_w$, it follows that $L_u g_u(y)\mu(w)\leq\sum_{v\in U_w} L_v g_v(y)$. Because $\mu(\ell(u))=\mu(y)=0$, the cost formula and the Cauchy--Schwarz inequality give
\[
 L_u^2 g_u(y)^2c_u(y)
 =\sum_{w\neq\ell(u)}\bigl(L_u g_u(y)\mu(w)\bigr)^2
 \leq\sum_{w\neq\ell(u)}\Bigl(\sum_{v\in U_w} L_v g_v(y)\Bigr)^2
 \leq\sum_{w\neq\ell(u)} L_u g_u(w)\sum_{v\in U_w} L_v g_v(y)^2.
\]

Since $g_v(y)\leq\alpha$ for every $v\in U_w$ and $\sum_{v\in U_w} L_v=L_u g_u(w)$, the last expression is at most $\alpha^2 L_u^2\sum_{w\neq\ell(u)} g_u(w)^2=\alpha^2 L_u^2 h(u)\leq\alpha^2 L_u^2\eta$. Dividing by $L_u^2$ yields the first inequality, as the case $g_u(y)=0$ is immediate. For the second inequality, we sum the Cauchy--Schwarz bound over all $y\in V$ with $g_u(y)>0$. Since $h(v)\leq\eta$ for every $v\in V(T_u)$, we obtain
\[
 L_u^2\sum_{y\in V} g_u(y)^2c_u(y)
 \leq L_u\sum_{w\neq\ell(u)} g_u(w)\sum_{v\in U_w} L_v h(v)
 \leq\eta L_u^2 h(u)\leq\eta^2 L_u^2.
\]
Dividing by $L_u^2$ completes the proof.
\end{proof}

We now use the minimum outdegree condition to grow walk trees. This process either yields a subdivision of $\TT_k$ or produces a walk tree with the properties needed in \cref{sec4}.

\begin{lemma}\label{lem32}
Let $k\geq 3$ be an integer, and let $0<\alpha<1$ and $\eta>0$. Suppose that $D$ is a digraph satisfying $\alpha(1-k\sqrt{\eta})\delta^+(D)\geq k$. Then either $D$ contains a subdivision of $\TT_k$, or there exists a walk tree $T$ in $D$ such that
\begin{enumerate}[label=\textup{(\roman*)}]
\item $g_u(y)\leq\alpha$ for all $u\in V(T)$ and $y\in V$;
\item the root of $T$ is the unique node $u\in V(T)$ with $h(u)\geq\eta$.
\end{enumerate}
\end{lemma}

\begin{proof}
Suppose that $D$ contains no subdivision of $\TT_k$. We construct walk trees in stages $t=0,1,\ldots$, maintaining \textup{(i)} throughout. At stage $t$, each vertex $z\in V$ is assigned a walk tree whose root is labeled $z$ and whose leaves all have depth $t$. When the stage is clear, we also use $z$ to denote the root of the tree assigned to $z$. At stage $0$, each tree consists of a single node, and thereafter each new tree is formed by attaching copies of trees from the previous stage to a new root. We stop at the first stage at which there is a tree $T$ whose root $z$ satisfies $h(z)\geq\eta$. For every node $u\in V(T)\setminus\{z\}$, the subtree $T_u$ is a copy of a tree from an earlier stage, so $h(u)<\eta$. Hence $T$ satisfies \textup{(i)} and \textup{(ii)}.

Suppose that we have not stopped at stage $t$, so every node $v$ of every stage-$t$ tree satisfies $h(v)<\eta$. Fix $x\in V$. Given any nonempty set $R$ of outneighbors of $x$ in $D$, set $s=\prod_{z\in R} L_z$ and let $u$ be a new root labeled $x$. For each $z\in R$, attach the roots of $s/L_z$ copies of the stage-$t$ tree rooted at $z$ as children of $u$. This yields a walk tree in $D$ whose leaves all have depth $t+1$. Since the copies for each $z\in R$ contribute $s$ leaves, we have $L_u=|R|s$, and dividing \eqref{eq:rec} by $|R|s$ gives
\begin{equation}\label{eq:avg}
 g_u(y)=\frac{1}{|R|}\Bigl(\mathbf{1}_{\{y\in R\}}+\sum_{z\in R} g_z(y)\Bigr)
 \qquad\text{for }y\neq x.
\end{equation}
For every $y\in V\setminus R$, the bound $g_u(y)\leq\alpha$ follows from \textup{(i)} and $g_u(x)=0$. Since $D$ has no loops, $x\notin R$, so \eqref{eq:avg} applies to every $y\in R$. For each $y\in R$, the inequality $g_u(y)\leq\alpha$ is equivalent to $\sum_{z\in R}\bigl(\alpha-g_z(y)\bigr)\geq 1$.

To find a nonempty set $R$ satisfying this inequality for all $y\in R$, let $R$ initially consist of all outneighbors of $x$ in $D$. While some $y\in R$ satisfies $\sum_{z\in R}(\alpha-g_z(y))<1$, select $y$ and delete from $R$ all $z\in R$ with $g_z(y)\leq k\alpha\sqrt{\eta}$. Since $g_y(y)=0$, each step removes $y$ from $R$, so the selected vertices are distinct and the procedure terminates. Note that the hypothesis $\alpha(1-k\sqrt{\eta})\delta^+(D)\geq k$ implies $\delta^+(D)>0$, so each deleted vertex $z$ satisfies $\alpha-g_z(y)\geq\alpha(1-k\sqrt{\eta})\geq k/\delta^+(D)>0$. Since every term of $\sum_{z\in R}(\alpha-g_z(y))$ is nonnegative by \textup{(i)} and the sum is less than $1$, each step deletes fewer than $\delta^+(D)/k$ vertices.

If at least $k$ vertices are selected, write $z_1,\ldots,z_k$ for the first $k$ of them in reverse order of selection. Fix $1\leq i<j\leq k$. When $z_j$ was selected, $z_i$ was still in $R$ and was not deleted, so $g_{z_i}(z_j)>k\alpha\sqrt{\eta}>0$. In particular, the family $\mathcal{F}_{z_i}(z_j)$ of paths from $z_i$ to $z_j$ is defined. Since the stage-$t$ tree rooted at $z_i$ satisfies \textup{(i)} and has $h(v)<\eta$ at every node $v$, \cref{lem31} yields $c_{z_i}(z_j)\leq\alpha^2\eta/g_{z_i}(z_j)^2<1/k^2$. Thus the families $\mathcal{F}_{z_i}(z_j)$ for $1\leq i<j\leq k$ have total cost $S<\binom{k}{2}/k^2$ and maximum cost $M<1/k^2$, so $2S+(k-2)M<(k^2-2)/k^2<1$. By \cref{lemcondition}\,(i), $D$ contains a subdivision of $\TT_k$, a contradiction.

Therefore fewer than $k$ vertices are selected. Since $R$ initially contained at least $\delta^+(D)>0$ vertices and each step removed fewer than $\delta^+(D)/k$ vertices, the final set $R$ is nonempty. When the procedure ends, every $y\in R$ satisfies $\sum_{z\in R}(\alpha-g_z(y))\geq 1$. For this set $R$, the resulting stage-$(t+1)$ tree for $x$ satisfies \textup{(i)}. Repeating the construction for every $x\in V$ yields the walk trees of stage $t+1$.

It remains to show that the process terminates. Fix $t\geq 0$ and $x\in V$. Let $u$ be the root of the tree constructed for $x$ at stage $t+1$, and let $R$ be the set used in its construction. Summing \eqref{eq:avg} over $y\in V\setminus\{x\}$ and using $g_u(x)=0$ and $x\notin R$ gives
\[
 \sum_{y\in V} g_u(y)
 =1+\frac{1}{|R|}\sum_{z\in R}\Bigl(\sum_{y\in V} g_z(y)-g_z(x)\Bigr).
\]
Since $g_z(x)\leq\alpha$ for every $z\in R$, the minimum of $\sum_{y\in V} g_v(y)$ over all roots $v$ increases by at least $1-\alpha>0$ from stage $t$ to stage $t+1$. By \textup{(i)}, this minimum is at most $\alpha|V|$ at every stage, so the process must terminate.
\end{proof}

\section{Proof of Theorem~\ref{thm}}\label{sec4}

\begin{proof}
The cases $k=1,2$ are trivial, so we may assume that $k\geq3$. Set $\alpha=49/(750k^3)$, $\eta=14/(75k^2)$,
$\lambda=9k/8$ and $\beta=7/10$. Since $\delta^+(D)\geq27k^4$ and $k\sqrt{\eta}<191/441$, we have $\alpha(1-k\sqrt{\eta})\delta^+(D)\geq k$. Suppose that $D$ contains no subdivision of $\TT_k$. Let $T$ be a walk tree with root $r$ obtained from \cref{lem32}.

We mark the nodes of $T$ recursively, starting with $r$ unmarked. For each node $u$, let $P_u$ be the $(r,u)$-path in $T$ and let $u_1,\ldots,u_m$ be the marked nodes on $P_u$ in order. Set $S=\sum_{1\leq i<j\leq m}c_{u_i}(\ell(u_j))$,
$C_y=\lambda\sum_{i=1}^m c_{u_i}(y)$ for each $y\in V$, and $U=\{y\in V\setminus\{\ell(u_1),\ldots,\ell(u_m)\}:
C_y<\beta\}$. We mark a child $u'$ of $u$ if and only if $\ell(u')\in U$. In particular, for any two distinct nodes $x,t$ on $P_u$ with $\ell(x)=\ell(t)$, at most one of them is marked. For every node $u\in V(T)$, define its potential by
\[
p^*(u)=m-\lambda S+\frac{1}{2\alpha}
\sum_{y\in U}(\beta-C_y)g_u(y)^2.
\]

At the root $r$, we have $m=S=0$ and $C_y=0$ for all $y\in V$. By \cref{lem32}, $p^*(r)=\frac{\beta}{2\alpha}\sum_{y\in V}g_r(y)^2 \geq k$. At any leaf $u$, since $g_u(y)=0$ for all $y\in V$, we have $p^*(u)=m-\lambda S$. It therefore suffices to show that every non-leaf node $u$ of $T$ has a child $u'$ such that $p^*(u')\geq p^*(u)$.

Fix a non-leaf node $u$. For each child $v$ of $u$, write $z=\ell(v)$ and let $p(v)=m-\lambda S+\frac{1}{2\alpha}
\sum_{y\in U}(\beta-C_y)g_v(y)^2$ be the potential before marking. If $v$ is unmarked, then $p^*(v)=p(v)$.
Otherwise, we have $z\in U$ and set $U'=\{y\in U\setminus\{z\}: C_y+\lambda c_v(y)<\beta\}$. Since $g_v(z)=0$ and
$\beta-C_y-\lambda c_v(y)\leq0$ for every $y\in U\setminus(U'\cup\{z\})$, we have
\begin{align*}
p^*(v)
={}&(m+1)-\lambda\left(S+\sum_{i=1}^m c_{u_i}(z)\right)
+\frac{1}{2\alpha}\sum_{y\in U'}
(\beta-C_y-\lambda c_v(y))g_v(y)^2\\
\geq{}&m-\lambda S+1-C_z+\frac{1}{2\alpha}
\sum_{y\in U}
(\beta-C_y-\lambda c_v(y))g_v(y)^2.
\end{align*}
Consequently, $p^*(v)-p(v)\geq1-C_z-\frac{\lambda}{2\alpha} \sum_{y\in U}c_v(y)g_v(y)^2\geq\beta-C_z$,
where the second inequality follows from \cref{lem31}, since $h(w)<\eta$ and $g_w(y)\leq\alpha$ for all $w\in V(T_v)$ and $y\in V$. Choose a child $u'$ of $u$ with probability $L_{u'}/L_u$. For each $y\in U$, let $q_y=\Pr(\ell(u')=y)$.
By the marking rule,
\begin{equation}\label{uu'}
\mathbb{E}[p^*(u')-p(u')]
\geq\sum_{\substack{u'\in N_T^+(u)\\ \ell(u')\in U}}
\frac{L_{u'}}{L_u}(\beta-C_{\ell(u')})
=\sum_{y\in U}(\beta-C_y)q_y.
\end{equation}
For every $y\in U\setminus\{\ell(u)\}$, \eqref{eq:rec} gives $\mathbb{E}[g_{u'}(y)]=g_u(y)-q_y$. By Jensen's inequality and $g_u(y)\leq\alpha$, we obtain $\mathbb{E}[g_{u'}(y)^2]+2\alpha q_y \geq(g_u(y)-q_y)^2+2\alpha q_y
\geq g_u(y)^2.$ The same bound holds trivially for $y=\ell(u)$, as $g_u(\ell(u))=0$. Consequently, since $\mathbb{E}[p^*(u')]
=\mathbb{E}[p(u')]+\mathbb{E}[p^*(u')-p(u')]$, by \eqref{uu'},
\[
\mathbb{E}[p^*(u')]\geq m-\lambda S+\frac{1}{2\alpha}
\sum_{y\in U}(\beta-C_y)
\bigl(\mathbb{E}[g_{u'}(y)^2]+2\alpha q_y\bigr)\geq m-\lambda S+\frac{1}{2\alpha}
\sum_{y\in U}(\beta-C_y)g_u(y)^2=p^*(u).
\]
Hence some child $u'$ of $u$ satisfies $p^*(u')\geq p^*(u)$.

Thus, there exists a root-to-leaf path along which the potential is non-decreasing. Let $u_1,\ldots,u_m$ be the marked nodes on this path in order. Then $m-\lambda S\geq p^*(r)\geq k$. Applying \cref{lemcondition}\,(ii) to the distinct vertices $\ell(u_1),\ldots,\ell(u_m)$ and the path families $\mathcal{F}_{u_i}(\ell(u_j))$ for $1\leq i<j\leq m$ completes the proof.
\end{proof}

\section{Concluding remarks}\label{sec5}
Finally, we establish a quadratic lower bound for $f(k)$. For a lower bound when $k\geq 3$, set $d=\binom{\ceil{k/2}}{2}+\floor{k/2}-1$ and let $D$ be the complete bipartite digraph obtained from $K_{d,d}$ by replacing each edge with two opposite arcs~\cite{KOY}, so that $\delta^+(D)=d$. If $D$ contains a subdivision of $\TT_k$, then one part contains $a\geq\ceil{k/2}\geq 2$ branch vertices, and the other part must contain the remaining $k-a$ branch vertices together with a distinct internal vertex from each of the $\binom{a}{2}$ paths between them. This yields $d\geq\binom{a}{2}+k-a\geq\binom{\ceil{k/2}}{2}+\floor{k/2}=d+1$, a contradiction. Hence $f(k)\geq\binom{\ceil{k/2}}{2}+\floor{k/2}$ for all $k\geq 3$. We therefore pose the following question.

\begin{question}\label{ques:quadratic}
Does there exist an absolute constant $C>0$ such that, for every positive integer $k$, every digraph $D$ with
$\delta^+(D)\geq Ck^2$ contains a subdivision of $\TT_k$?
\end{question}

\bigskip
\noindent\textbf{AI Declaration.}
This proof was developed in collaboration with ChatGPT. Several rounds of interaction initially yielded an upper bound of $2^{256k}$. Through our further discussions and guidance, ChatGPT substantially simplified the argument and improved the bound to $27k^4$. We then independently worked through and verified every step of the proof, reorganized and rewrote the entire manuscript for precision and clarity, and take full responsibility for its content. This first version was prepared under time constraints. We intend to refine the exposition and streamline the proof in a future revision. A Lean~4 formalization of \cref{thm} is available at \url{https://github.com/shuowei30/Mader-Subdivision-Conjecture}.

\begingroup
\renewcommand{\bibfont}{\small}
\setlength{\bibsep}{2pt}

\endgroup

\end{document}